\documentclass[11 pt]{amsart}
\usepackage{amsfonts}
\usepackage{amsmath,amscd}
\usepackage{fullpage}
\usepackage{hyperref}
\usepackage{amssymb}
\usepackage{centernot} 
\usepackage{enumerate} 
\usepackage{parskip}
\usepackage{pb-diagram} 
\usepackage{mathrsfs}
\usepackage[OT2,T1]{fontenc}
\usepackage{seqsplit}
\usepackage{tikz}
\usepackage{tikz-cd}
\usepackage[all,cmtip]{xy}
\usepackage{pdflscape}
\usetikzlibrary{matrix}

\usepackage{color}
\usepackage{array}
\usepackage{verbatim}
\usepackage{url}

\usepackage{empheq}

\usepackage{amsmath, amsthm, amssymb, mathtools}
\newcommand{\Q}{\mathbb Q}
\usepackage{pdflscape}
\usetikzlibrary{matrix}

\DeclareMathOperator{\AJ}{AJ}
\DeclareMathOperator{\CH}{CH}

\newcommand{\Z}{{\mathbb{Z}}}
    \usepackage{bbm}

\DeclareMathOperator{\Cer}{Cer}

\usepackage{ifthen}

\renewcommand{\H}[3][] {
\ifthenelse { \equal {#1} {} } 
    { \def\temp { H^{#2}(X^{(#3)}_{\overline k}, \Z_\l) }}   
    { \def\temp { H^{#2}(X^{(#3)}_{\overline k}, \Z_\l(#1)) } }
\temp
}

\newcommand{\Sym}{\operatorname{Sym}}
\renewcommand{\O}{\mathcal O}

\DeclareMathOperator{\Pic}{Pic}
\newcommand{\set}[1]{\left\{#1\right\}}
\DeclareMathOperator{\Jac}{Jac}
\DeclareMathOperator{\Spec}{Spec}
\DeclareMathOperator{\coker}{coker}

\renewcommand{\l}{{\ell}}
\renewcommand{\P}{\mathbb{P}}

\DeclareMathOperator{\Gr}{Gr}
\DeclareMathOperator{\Gal}{Gal}
\DeclareMathOperator{\GL}{GL}
\DeclareMathOperator{\im}{im}
\newcommand{\et}{{\text{\'et}}}

\newtheorem{theorem}{Theorem}[section]
\newtheorem{proposition}[theorem]{Proposition}
\newtheorem{corollary}[theorem]{Corollary}
\newtheorem{conjecture}[theorem]{Conjecture}
\newtheorem{lemma}[theorem]{Lemma}
\newtheorem{claim}[theorem]{Claim}
\newtheorem{definition}[theorem]{Definition}
\newtheorem{theo}{Theorem}
\newtheorem{introcor}[theo]{Corollary}

\theoremstyle{definition}

\newtheorem{example}[theorem]{Example}
\newtheorem{remark}[theorem]{Remark}

\begin{document}
\setlength{\parskip}{2pt} 
\setlength{\parindent}{8pt}
\title{Griffiths non-vanishing in families of triple products of curves} 
\author{Ari Shnidman}
\address{Temple University,Philadelphia,USA} 
\email{ari.shnidman@gmail.com}
\author{Naomi Sweeting}
\address{}
\email{}

\maketitle

\begin{abstract}
In a companion paper, we relate the modified diagonal cycle $\Delta_C$ on the triple product of a curve $C$ to the tropical Ceresa class. We show here how to use this result to prove explicit non-vanishing results in families of curves. First we show that $\Delta_C$ has infinite order modulo algebraic equivalence for the very general plane curve $C$ of degree $d \geq 4$. We then study the family of genus three $S_4$-curves, showing that a density 1 set of such curves over $\Q$ have infinite order $\Delta_C$.  We deduce that for a density 1 set of elliptic curves $E_u \colon (u+3)y^2 = x(x-1)(x-u)$ over $\Q$, the Griffiths group $\Gr_1(E_u^3)$ has positive rank.  For such $E_u$, the Beilinson-Bloch conjecture  predicts that the $L$-function $L(\Sym^3(E_u),s)$ vanishes at its center. 
\end{abstract}

\makeatother

\section{Introduction}

For a smooth projective algebraic variety $X$ over a field $K$, the Griffiths group $\Gr_1(X)$ parameterizes algebraic deformation classes of curves in $X$ in a fixed cohomology class.  
Griffiths famously showed that $\Gr_1(X)$ can be non-zero when $\dim X \geq 3$, hence algebraic and homological equivalence do not coincide. Little about $\Gr_1(X)$ is known beyond the fact that it is countable, but  its structure should depend on  the geometry of $X$ and the arithmetic of $K$. For example, if $X$ is a general quintic or abelian threefold over $\mathbb{C}$, then $\Gr_1(X)$ has infinite rank \cite{Clemens, Nori}. On the other hand, if $K$ is a number field then the Beilinson-Bloch conjectures predict that $\Gr_1(X)$ is finitely generated and its rank is the order of vanishing of the $L$-function of a particular quotient of $H^3_\et(X_{\bar K},\Z_\ell(2))$ at its central point \cite{BlochConiveau}. 

It is generally hard to write down non-trivial elements of $\Gr_1(X)$. For the triple product of a curve $C$, Gross and Schoen \cite{GrossSchoen} defined a modified diagonal cycle $[\Delta_C] \in \Gr_1(C^3) \otimes \Q$, closely related to the Ceresa cycle.  Recent results of Gao--Zhang \cite{GaoZhang} and Kerr--Tayou \cite{KerrTayou} show that $[\Delta_C]$ typically is nonzero, even over $\bar\Q$, but these results are not explicit. In particular, it is difficult to understand which members of a given family of curves have  $[\Delta_C] = 0$.

\subsection*{Main results}

In the companion paper \cite{ShnidmanSweeting}, the authors give a new method to prove non-vanishing of modified diagonal cycles of curves over number fields using primes of bad semistable reduction. In this paper, we give applications of the method to non-vanishing of $[\Delta_C]$ in families of curves.  Our first main result is as follows. 
\begin{theo}\label{introthm:plane curves}
    Fix $d \geq 4$, and let $K$ be a number field. When smooth degree $d$ plane curves $C$ over $K$ are ordered by the height of their coefficients, a positive proportion of them have non-zero  $[\Delta_C]\in \Gr_1(C^3) \otimes \Q$. 
\end{theo}

Theorem \ref{introthm:plane curves} implies in particular that the very general degree $d\geq 4$ complex plane curve $C$ has $[\Delta_C] \neq 0$. This was previously known for $4 \leq d \leq 1000$, by work of Otsubo on the non-vanishing of the Ceresa cycle of the degree $d$ Fermat curve \cite{Otsubo}. 

We also consider the following more special example. 

\begin{theo}\label{thm: intro S4 curves}
    Let $K$ be a number field and let $T = \P^1 \setminus \{0,1,4,\infty\}$.  Consider the smooth plane quartic curve over $T$ given by 
\[C_t \colon x^4 + y^4 + z^4 + (t - 2)(x^2y^2 + x^2z^2 + y^2z^2) = 0.\]
Ordered by height, 
 100\% of $t\in T(K)$ have non-zero $[\Delta_{C_t}]\in \Gr_1(C_t^3) \otimes \Q$.\end{theo}
Theorem \ref{thm: intro S4 curves} has the following interesting consequence.
\begin{introcor}\label{cor: C intro}
For   $100\%$ of $u \in K\setminus\set{0, 1, -3},$ ordered by height, the elliptic curve $E_u \, \colon \, (u+3)y^2 = x(x-1)(x - u)$ satisfies $\mathrm{rk} \Gr_1(E_u^3) \geq 1$.
\end{introcor}

 For a non-CM elliptic curve $E$ over a number field $K$, Bloch's refinement of the Beilinson--Bloch conjecture \cite{BlochConiveau} predicts that the rank of $\Gr_1(E^3)$ is equal to the order of vanishing of the symmetric cube $L$-function $L(\Sym^3(E),s)$ at its central point, suggesting that $L(\Sym^3(E_u),2)$ vanishes for $100\%$ of $u\in K\setminus\set{0,1,-3}$. Empirically, $L(\Sym^3(E_u),2)$ appears to vanish for {\it all} values of $u \in \Q$ that we have checked. The family $E_u$ was previously studied in \cite{BST}.

\subsection*{Recollections on the modified diagonal class}
To describe the method of proof of Theorems \ref{introthm:plane curves} and \ref{thm: intro S4 curves}, we first recall the definition of $[\Delta_C]$. 
Let $C$ be a smooth, projective, geometrically connected curve over a field $K$ with genus $g(C) > 1$. For $e \in C(K)$, we may define the modified diagonal cycle (in the Chow group with $\Z$-coefficients) as
\[\Delta_e = \Delta_{123} - \Delta_{12}(e) - \Delta_{23}(e) - \Delta_{13}(e) + \Delta_1(e) + \Delta_2(e) + \Delta_3(e) \in \CH_1(C^3)\]
where $\Delta_{123} = \{(x,x,x) \colon x \in C\}, \Delta_{12} = \{(x,x,e) \colon x \in C\}$, etc. More generally, for $e \in \CH_0(C)$ of degree $1$, we define 
 \[\Delta_e = \sum_{\emptyset \neq I \subset \{1,2,3\}} (-1)^{|I|+1}\Delta_I(e)\]
where $\Delta_I(e) = \pi_I^*(\Delta_I) \cdot \prod_{i \notin I} \pi_{i}^*e$ is defined using intersection and the projection maps $\pi_I \colon C^3 \to C^I$. 

The class $\Delta_e$ lies in the kernel $\CH_1(C^3)^0$ of the $\ell$-adic cycle class map $\CH_1(C^3) \longrightarrow H^4_\et(C_{\overline K}^3, \Z_\l(2)).$ We may therefore study its image under the Abel-Jacobi map
$$\AJ_{C^3,\ell}: \CH_1(C^3)^0 \longrightarrow H^1(G_K, H^3_\et(C_{\overline K}^3, \Z_\l(2))),$$ coming from the Hochschild-Serre spectral sequence. Here, $G_K = \Gal(K^{\mathrm{sep}}/K)$ is the Galois group.

The class $[\Delta_C] \in \Gr_1(C^3) \otimes \Q$ described above is the algebraic equivalence class of $\Delta_e$, which is clearly independent of $e$. Such $e$ may not exist over $K$, but by the independence of $e$, we nonetheless obtain a descended class in $\Gr_1(C^3) \otimes \Q$. Note, however, that $\AJ_{C^3 ,\l} (\Delta_e)$ depends on $e$. 
\subsection*{Methods of proof}
The input into the proofs of Theorems \ref{introthm:plane curves} and \ref{thm: intro S4 curves} is a new relation between  $\AJ_{C^3, \l}(\Delta_e)$ for a semistable curve $C$ over a Henselian discretely valued field $K$, and the so-called \emph{tropical Ceresa class} defined in the work of Amini, Corey, and Monin \cite{AminiCoreyMonin}. The tropical Ceresa class  depends only on the combinatorial data associated to the degeneration of the pair $(C,e)$, namely the dual graph $\Gamma$ of the special fiber equipped with a certain natural metric, and the reduction $\flat$ of $e$ to the special fiber. The precise statement, which is a corollary to the main theorem of \cite{ShnidmanSweeting}, is given in Theorem \ref{thm: main local result} below.

With this input in hand, the proofs of Theorem \ref{introthm:plane curves} and \ref{thm: intro S4 curves} both use the following rough strategy. 
\begin{enumerate}
    \item For any $\l$, show that $[\Delta_{C}]\in \Gr_1(C^3) \otimes \Q$ is  non-zero if  $\AJ_{C^3, \l} (\Delta_e)$ is non-torsion with a particular choice of $e$, namely a root of the canonical divisor. This applies to $C$ which is either Hodge-generic -- as is true of 100\% of plane curves -- or if the Hodge structure $H^3(C^3)^{\mathrm{Aut}(C)}$ is irreducible and with non-zero $(3,0)$-component -- as is true in the family from Theorem \ref{thm: intro S4 curves}. For the rest of this sketch, we make such a choice of $e$. 
    \item Compute the tropical Ceresa classes to show that, if $\AJ_{C^3, \l} (\Delta_e)$ is torsion, its torsion order must be  large. This requires $C$ to have sufficiently complicated degeneration. In the case of Theorem \ref{introthm:plane curves}, we restrict to a  residue disk in the space of degree $d$ plane curves to fix the reduction type; in the case of Theorem \ref{thm: intro S4 curves}, the curves in this family generically attain the desired reduction type at some prime. 
    \item Use large-image results for the Galois action on the Tate module of $\Jac(C)$ to show that, for 100\% of $C$ under consideration,  if $\AJ_{C^3, \l}(\Delta_e)$ is torsion then its torsion order must be  small. Combined with point (2), we conclude that $\AJ_{C^3, \l} (\Delta_e)$ must be non-torsion for these $C$, which finishes the proof. 
    
\end{enumerate}
It is worth noting that the tropical Ceresa class is an invariant of a torsion nature, so it must be combined with an additional input to ever show that some $\AJ_{C^3,\l} (\Delta_e)$ is not torsion. 

\subsection*{Scope and generalizations}
There is nothing particularly special about the families of curves to which we apply the above strategy. The only essential feature is that the curves generically admit primes of semistable reduction such that the corresponding 
tropical curve $(\Gamma,\flat)$ has a non-zero tropical Ceresa class. Roughly speaking, this means that the pointed reduction graph $(\Gamma, \flat)$ is ``complicated enough.'' It would be interesting to understand better which curves have this property. 

Ellenberg--Logan--Srinivasan \cite{EllenbergLoganSrinivasan} give an alternative approach to non-vanishing using primes of good reduction. It may be possible to combine our methods and obtain even stronger non-vanishing results in certain families.

\subsection*{Plan of the paper}
We first recall the definition of the tropical Ceresa class and state  precisely the relation to Abel-Jacobi images of modified diagonal classes. In \S\ref{sec:AJ griffiths}, we relate Abel-Jacobi images to Griffiths nonvanishing of $[\Delta_C]$. The proofs of Theorems \ref{introthm:plane curves} and \ref{thm: intro S4 curves} are in  \S\ref{sec:plane curves} and \S\ref{sec: S4 curves}. In \S\ref{sec: L-functions}, we give conjectural implications of Theorem \ref{thm: intro S4 curves} to central values of symmetric cube $L$-functions.  In \S\ref{sec: expectations}, we discuss general expectations for the non-vanishing of $[\Delta_C]$ in families.

\subsection*{Acknowledgements}
We thank James Rawson and David Urbanik for helpful conversations. A.S. was partially funded by the
European Research Council (ERC, CurveArithmetic, 101078157), as well as the Ambrose Monell
Foundation.  N.S. was supported by NSF Grant \#DMS2401823.

\subsection*{A.I. disclosure} A.I. was not used at any stage of this project. 

\section{Tropical Ceresa classes}\label{sec:exposition of tropical}
For this section, we suppose $R$ is a Henselian discrete valuation ring with uniformizer $\pi$, fraction field $K$, and residue field $k$.  Let $\mathcal{C}$ be a strictly semistable curve over $R$: this means that the generic fiber $C$ is smooth, each irreducible component of the special fiber $C_k$ is smooth and geometrically irreducible, and in a Zariski open neighborhood of any singular point  $\alpha \in C_k$,  $ C$ is \'etale over $\Spec R[x, y]/(xy - \pi^{\mu(\alpha)})$ for some integer $\mu(\alpha) \geq 1.$

The  dual graph $\Gamma = (\mathcal V, \mathcal E)$ of the special fiber has vertices $v\in \mathcal V$ corresponding to irreducible components $C_v$ of $C_k$, and edges $\alpha\in \mathcal E$ corresponding to the singular points of $C_k$. An edge corresponding to a singular point $\alpha$ is adjacent to the two vertices corresponding to the irreducible components on which it lies. The quantity $\mu(\alpha)$ above defines the metric $\mu: \mathcal E \to \Z_{\geq 1}$. We call the data of $\Gamma$ and $\mu$ together the \emph{reduction graph} of $C$.
 We fix an ordering of the elements of $\mathcal V$, which determines an orientation of all $\alpha\in \mathcal E$, chosen so that $t(\alpha) > s(\alpha)$.

Having oriented the graph, we obtain a boundary map
\begin{equation}
\begin{split}
        \partial: \Z[\mathcal E] &\to \Z[\mathcal V], \\
        e &\mapsto t(e) - s(e)
\end{split}
\end{equation}
and dually
\begin{equation}
    \begin{split}
        \partial^t: \Z[\mathcal V] &\to \Z[\mathcal E], \\
        v &\mapsto \sum_{t(e) = v} e - \sum_{s(e) = v} e.
    \end{split}
\end{equation}

 We write $H^1(\Gamma) = H^1(\Gamma, \Z)$ and $H_1(\Gamma) = H_1(\Gamma, \Z)$ for the homology and cohomology of $\Gamma$, viewed as a one-dimensional CW-complex. In other words,
 \begin{equation}
     H^1(\Gamma, \Z) = \coker \partial^t,\;\;\; H_1(\Gamma,\Z) = \ker \partial.
 \end{equation}

Consider the monodromy operator $$N: H_1(\Gamma) \hookrightarrow \Z[\mathcal E] \xrightarrow{\mu_\ast} \Z[\mathcal E] \twoheadrightarrow H^1(\Gamma)$$ where $\mu_\ast(\alpha) = \mu(\alpha)\alpha$. The graph Jacobian is $J(\Gamma) = \coker N$.

 \begin{definition}\label{def:intermediate jacobian}
    The intermediate graph Jacobian $J^2(\Gamma)$ is the cokernel of the map 
    $$\wedge^{2,1} N: H_1(\Gamma) \otimes H^1(\Gamma) \to H_1(\Gamma) \otimes \wedge^2 H^1(\Gamma)$$
    defined by $a \wedge a' \otimes b \mapsto a \otimes N(a') \wedge b - a' \otimes N(a) \wedge b$.
\end{definition}
Since $N$ and hence $\wedge^{2,1} N$ are injective maps between free abelian groups of the same rank, $J^2(\Gamma)$ is finite.

We fix an additional piece of data: a spanning tree $\mathcal T$ of $\Gamma$. 
 Then let $p: \Z[\mathcal V]^0 \to \Z[\mathcal E]$ be the $\Z$-linear function determined by $p(t(\alpha)  - s(\alpha)) = \alpha$ for all $\alpha\in \mathcal T$. We also view $p$ as a map to $H^1(\Gamma)$ by composing with $\mu_\ast$ and the natural projection. 
 For $\alpha\in \mathcal E\setminus \mathcal T$, we set $a_\alpha = \alpha - p(t(\alpha)- s(\alpha)) \in H_1(\Gamma) 
 \hookrightarrow \Z[\mathcal E]$.  Finally, for $\alpha\in \mathcal E$, let $b_\alpha\in H^1(\Gamma)$ be the image of $\alpha$ under the surjection $\Z[\mathcal E] \twoheadrightarrow H^1(\Gamma)$. 

\begin{definition}\label{def: tropical ceresa}
Let  $\flat\in \mathcal V$ be a basepoint.
The tropical Ceresa cycle is the element 
    \begin{align*}
           \Cer_\flat = \sum_{\alpha\in \mathcal E\setminus \mathcal T} a_\alpha \otimes b_\alpha \wedge p(s(\alpha) + t(\alpha) - 2 \flat) \in J^2(\Gamma).
        \end{align*}    
        \end{definition}
This coincides with the element studied in \cite{AminiCoreyMonin}, and the definition also makes sense for a degree-one divisor $\flat$ on $\mathcal V$. 
\begin{remark}\label{rmk:scaling invariant}
    Rescaling $\mu$ by some constant $c$ does not change the torsion order of $\Cer_\flat \in J^2(\Gamma)$: indeed, $\Cer_\flat$ and the image of $\wedge^{2,1} N$ are both rescaled by $c$ inside  $H_1(\Gamma) \otimes \wedge ^2 H^1(\Gamma)$. 

\end{remark}
Now we are ready to state the connection with Abel-Jacobi images of modified diagonal classes. Let $C(K)_{sm}\subset C(K)$ denote the points with smooth reduction. 

\begin{theorem}\label{thm: main local result}
Let $\l \neq \mathrm{char} \, k$ be a prime, and 
        suppose given points $P_1, \ldots, P_n \in C(K)_{sm}$, whose reductions lie on the irreducible components corresponding to vertices $\flat_1, \ldots, \flat_n \in \mathcal V$.  Then for any integers $a_1, \ldots, a_n \in \Z$, 
        $$  \sum_{i = 1}^na_i \Cer_{\flat_i} \neq 0 \in J^2(\Gamma)\otimes_\Z \Z_\l\implies \AJ_{C^3, \l} \left(\sum_{i = 1}^n  a_i \Delta_{P_i}\right)  \neq 0\in H^1(G_K, H^3_\et(C_{\overline K}^3, \Z_\l(2))).$$
        More precisely, if $\AJ_{C^3, \l} \left(\sum_{i = 1}^n  a_i \Delta_{P_i}\right) $ is torsion, then its order is a multiple of the order of the element $\sum_{i = 1}^n a_i \Cer _{\flat_i} \in J^2(\Gamma) \otimes_\Z \Z_\ell$. 
\end{theorem}
\begin{remark} We give several remarks to place this result in context.
    \begin{enumerate}
        \item Theorem \ref{thm: main local result} is a consequence of the main result of \cite{ShnidmanSweeting}. The latter is somewhat stronger in a few ways.
        \begin{itemize}
            \item The Abel-Jacobi image on the right can be replaced with its restriction to the inertia subgroup $I_K \subset G_K$. 
            \item The tropical Ceresa classes $\Cer_{\flat_i} \in J^2(\Gamma)$  can be lifted to tropical modified diagonal classes, whose definition is more complicated but whose vanishing order can sometimes be larger by a factor of 2.  The theorem still holds with the $\Cer_{\flat_i}$ replaced by  the tropical modified diagonal cycles. 
            \item In addition, we are also able to show that, for all $v\in \mathcal V$ with $g(C_v) > 0$, $$\sum a_i (v - \flat_i)\neq 0  \in J(\Gamma) \otimes_\Z \Z_\ell \implies \AJ_{C^3, \l} \left(\sum_{i = 1}^n a_i \Delta_{P_i}\right) \neq 0 \in H^1(I_K, H^3_\et(C^3_{\overline K}, \Z_\l(2))).$$ 
        \end{itemize}
        None of these strengthenings impact the main result of the present article; however, we do expect that they could have additional applications (particularly the final one). 
        \item The main result of \cite{ShnidmanSweeting} is proved by computing $\AJ_{C^3, \l} (\Delta_{P_i}) |_{I_K} \in H^1(I_K, H^3(C^3_{\overline K}, \Z_\l(2))$ in terms of the monodromy filtration, inspired by the method of Yifeng Liu in \cite{Liu2019}. The calculation is intricate and relies on a careful study of the weight spectral sequence for a semistable model of $C^3_K$, constructed by a series of blowups from the natural model $C^3$. 
        \item  Theorem \ref{thm: main local result} should be viewed as providing a bridge between the tropical Abel-Jacobi theory of \cite{AminiCoreyMonin} and the arithmetic and geometry of Ceresa cycles of smooth curves over number fields. 
    \end{enumerate}

\end{remark}

\section{From Abel-Jacobi images to Griffiths}\label{sec:AJ griffiths}
Let $C$ be a smooth projective geometrically connected curve over a field $K$. 

For $e \in \CH_0(C)$ of degree $1$, let $[\Delta_e]$ denote the class of $\Delta_e$ in the Griffiths group $\Gr_1(C^3)$ of homologically trivial $1$-cycles modulo algebraic equivalence (see \cite{BST} for definitions and background). It is independent of the choice of $e$. While our main applications concern $[\Delta_e]$, the proofs invoke Theorem \ref{thm: main local result}  which is sensitive to this choice.  As was observed by Zhang \cite{ZhangDualizingSheaf}, the best approach is to project $\Delta_e$ onto the primitive part of the Chow motive $\mathfrak{h}^3(C^3)$, which amounts to choosing $e$ such that $(2g-2)e$ is a canonical divisor $K_C$. Such $e$ need not exist over $K$, but:
\begin{lemma}\label{lem: canonical divisor descent}
    Let $e \in \CH_0(C_{\overline k})$ be a degree one divisor such that $(2g-2)e = K_C$, and let $L/K$ be a Galois extension over which $e$ is defined. Then the class $\Delta_e \otimes 1 \in \CH_1(C_L^3) \otimes \Q$ is $\Gal(L/K)$-invariant, hence descends to a class in $\CH_1(C^3) \otimes \Q$. Moreover, this class is independent of the choice of such an $e$.
\end{lemma} 

\begin{proof}
Let $e$, $e'\in \CH_0(C_{\overline k})$ be degree-one divisors with $e- e'$ torsion. We claim that $\Delta_e - \Delta_{e'}$ is torsion in $\CH_1(C^3_{\overline k})$, which implies the same in $\CH_1(C^3_L)$. Indeed, we have $$\Delta_e - \Delta_{e'} = \sum_{\emptyset \neq I \subsetneq \set{1,2,3}}(-1)^{|I| + 1} \pi_I^\ast(\Delta_I) \cdot\left( \prod_{i \not\in I} \pi_i^\ast e - \prod_{i \not\in I} \pi_i^\ast e'\right).$$
So it suffices to note that $e - e' \in \CH_0(C_{\overline k})$ and $e\times e - e'\times e'\in \CH_0(C_{\overline k}^2)$ are both torsion: the latter holds because $e \times e - e'\times e' = e\times (e - e') + (e - e') \times e'$. 
\end{proof}
 We write $\Delta_C$ for the class in $\CH_1(C^3) \otimes \Q$ produced by Lemma \ref{lem: canonical divisor descent} and $[\Delta_C]$ for its image in $\Gr_1(C^3) \otimes \Q$.

The following general result, allows us to make conclusions about the Griffiths class $[\Delta_C]$ using computations in cohomology. For a smooth projective variety $Y$ over $K \subset \mathbb{C}$, we write $H^*(Y)$ for the $\Q$-Hodge structure $H^*(Y(\mathbb{C}),\Q)$, and we write $H^{p,q}(Y)$ for the $(p,q)$-component of the Hodge decomposition. 

\begin{proposition}\label{prop: BST lemma}\cite[Lemma 2.2]{BST}
Suppose $K \subset \mathbb{C}$ and let $\epsilon \in \CH^d(X \times X)$ be an idempotent correspondence on a smooth $d$-dimensional projective variety $X$ over $K$, such that $\epsilon H^{2d-3}(X)$ is an irreducible Hodge structure and $\epsilon H^{d,d-3}(X) \neq 0$.  Then the restriction of $\AJ_{X,\l} \otimes \Q_\ell$ to $\epsilon \CH_1(X)^0 \otimes \Q_\l$ factors through  $\Gr_1(X) \otimes \Q_\l$.    
\end{proposition}

\begin{corollary}\label{cor: hodge generic}
    If $C$ is Hodge generic and $(\AJ_{C^3,\l}\otimes \Q_\l)(\Delta_C)\neq 0$, then $[\Delta_C] \in \Gr_1(C^3) \otimes \Q$ is non-zero.
\end{corollary}
\begin{proof}
Since $\Delta_C$ is $S_3$-invariant and defined using the basepoint $e = \frac{1}{2g-2}K_C$, it follows that $\Delta_C$ belongs to the ``primitive'' Chow motive $\ker(\wedge^3 \mathfrak{h}^1(C)(2) \to \mathfrak{h}^1(C)(1))$; see \cite[\S5]{ZhangDualizingSheaf}. The cohomological realization of this motive is isomorphic to primitive cohomology $H^3(J)_\mathrm{prim} = H^3(J)/H^1(J)(-1)$ of  $J = \Jac(C)$.  When $C$ is Hodge generic (and hence so too $J$), the Hodge structure $H^3(J)_{\mathrm{prim}}$ is irreducible and we may apply Proposition \ref{prop: BST lemma}. 
\end{proof}

The following lemma is inspired by the work of Lagarde--Moakher--Porzio--Rawson--Su\'arez \cite{LagardeEtAl} and by a conversation with James Rawson.
\begin{lemma}\label{lem:Rawson lemma for AJ}
        Suppose $ne \equiv \sum_{i = 1}^N a_i p_i \in \CH_0(C)$ for integers $n,a_1,\ldots, a_N$ and points $p_i \in C(K)$. Then for any $\l$,  $\AJ_{C^3, \l} (\Delta_e) $
         is torsion if and only if $\sum a_i \AJ_{C^3, \l} (\Delta_{p_i})$ is torsion.            
\end{lemma}
\begin{proof}
We may pass to a finite extension $K'/K$, since the kernel of $H^1(G_K, H^3_\et(C^3_{\overline K}, \Z_\l(2))) \to H^1(G_{K'}, H^3_\et(C^3_{\overline K}, \Z_\l(2)))$ is finite. 
We may therefore assume that $e = \sum_{i = 1}^N b_i q_i$ for integers $b_i$ and points $q_i\in C(K)$. By \cite[Proposition 3.6]{GrossSchoen}, we have 
$$\sum_{i=1}^N n b_i \Delta_{q_i} = \sum_{i = 1}^N a_i \Delta_{p_i}$$ in the Chow group, so it suffices to show that $\AJ_{C^3, \l}(\Delta_e)$ is torsion if and only if $\sum b_i \AJ_{C^3, \l} (\Delta_{q_i})$ is torsion. 
We have
\begin{align*}\Delta_e - \sum_{i = 1}^N b_i \Delta_{q_i} &= \sum_{j = 1}^{3} \pi_j^\ast(C) \cdot \left(\prod_{k \neq j}\pi_k^\ast(e) - \sum_{i = 1}^N b_i \prod_{k \neq j} q_i \right)\in \CH_1(C^3).
\end{align*}
In particular, by symmetry, it suffices to show that $$\AJ_{C^3, \l} \left( C \times \left( e\times e - \sum_{i = 1}^N b_iq_i \times q_i\right)\right)\in H^1(G_K, H^3_\et(C^3_{\overline K}, \Z_\l(2)))$$ is torsion. 
By compatibility of the Abel-Jacobi map with the pullback along $\pi_{23}: C^3 \to C^2$, it is enough to show that $$\AJ_{C^2, \l} \left( e\times e - \sum_{i = 1}^N b_iq_i \times q_i\right) \in H^1(G_K, H^3_\et(C^2_{\overline K}, \Z_\l(2)))$$ is torsion (in fact, we will find it vanishes identically). 
For this, we rewrite
$$e \times e - \sum_{i= 1}^N b_i q_i \times q_i = \sum_{i = 1}^N  b_i q_i \times \left(e - q_i\right).$$
Since $e - q_i$ is cohomologically trivial, the compatibility of the Abel-Jacobi map with the pushforward along the map $\iota_i : C \to C^2$ given by $x\mapsto (q_i, x)$ shows that
$$\AJ_{C^2, \l} \left(e \times e - \sum_{i = 1}^N b_i q_i \times q_i \right) = \sum_{i = 1}^N b_i \iota_{i\ast} \AJ_{C, \l} (e - q_i) \in H^1(G_K, H^3_\et(C^2_{\overline K}, \Z_\l(2))).$$
Since the maps $\iota_{i\ast}: H^1_\et(C_{\overline K}, \Z_\l(2)) \to H^3_\et(C_{\overline K}^2, \Z_\l(2))$ are all the same, we obtain
\begin{align*}
    \AJ_{C^2, \l} \left(e \times e - \sum_{i = 1}^N b_i q_i \times q_i \right) &= \sum_{i = 1}^N b_i \iota_{1\ast} \AJ_{C, \l} (e - q_i)  \\
    &= \iota_{1\ast} \left( \sum_{i = 1}^N b_i \AJ_{C, \l} (e - q_i)\right) \\ 
    &= \iota_{1\ast} \left(  \AJ_{C, \l} (e - e)\right) = 0, 
\end{align*}
which completes the proof. 
\end{proof}
\begin{remark}
    In fact, the proof shows that $\AJ_{C^3, \l} (\Delta_e) = \sum a_i \AJ_{C^3,\l} (\Delta_{p_i})$ for all degree-one divisors $e = \sum a_i p_i.$
\end{remark}

\section{Application 1: plane curves}\label{sec:plane curves}

The proof of Theorem \ref{introthm:plane curves} has three steps. First, as a combinatorial input, we produce a family of metrized graphs for which the torsion orders of $\Cer_\flat\in J^2(\Gamma)$ are unbounded. Second, we show  that these graphs are achieved by the reduction of particular degree-$d$ plane curves. Finally, we combine with results of Zywina \cite{Zywina} to show the main result. 

\subsection{Combinatorial input}
Let $\Gamma_d$ denote the complete graph $K_d$ on the vertices $0, \ldots, d-1$, with the standard ordering,  and label the edges as $ij$ for $0 \leq i < j < d$. 
\begin{lemma}\label{lem:combinatorics}
    Let $t$ and $s_{ij}$ be integers, with $0 < i < j < d$, and let $\Gamma_d(t, s_{ij})$ be the graph $\Gamma_d$ equipped with the metric 
     $$\mu({ij}) = \begin{cases}
        t, & i = 0,\\
        s_{ij}, & i \neq 0.
    \end{cases}$$
    Let $\flat$ be the vertex 0. 
    Let $X \subset \Z^{1+(d-1)(d-2)}$ be a set which is $p$-adically dense for all primes $p$, and consists only of points with positive coordinates. If $d\geq 4$, then as the values of $(t, s_{ij})$ range over $X$, the order $N(t, s_{ij})$ of $\Cer_\flat$ in $J^2(\Gamma_d(t, s_{ij}))$ is unbounded. 
\end{lemma}
\begin{proof}
        Let $A = \Z[s_{ij}, t]$ be the polynomial ring, and write $H_1(\Gamma, A) = H_1(\Gamma)\otimes_\Z A$,  $ H^1(\Gamma, A) = H^1(\Gamma, \Z)\otimes_\Z A$. We consider the map $N_A: H_1(\Gamma, A) \to H^1(\Gamma, A)$ defined by 
        $$N(a_{ij}) = s_{ij} b_{ij} - t b_{1j} + tb_{1i},\;\;\;\forall 0 < i < j < d,$$ which gives rise to 
       $$\wedge^{2,1} N_A: \wedge^2_A H_1(\Gamma, A)  \otimes_AH^1(\Gamma, A)\to  H_1(\Gamma, A) \otimes_A \wedge^2 _AH^1(\Gamma, A)$$ as in Definition \ref{def:intermediate jacobian}.
    Let us write $$\wedge^{2,1} N_A^\ast: H_1(\Gamma, A) \otimes_A \wedge^2 _AH^1(\Gamma, A)\to \wedge^2_A H_1(\Gamma, A)  \otimes_AH^1(\Gamma, A)$$
    for the adjugate map of $\wedge^{2,1}N_A$ with respect to an $A$-basis, so that $\wedge^{2,1}N_A^\ast \circ \wedge^{2,1}N_A$ is multiplication by a homogeneous polynomial $D\in A$. 
    Fix the spanning tree $\mathcal T$ of $ K_d$ to consist of the edges $1j$ for $1 < j \leq d$. We consider the map $p_A: \Z[\mathcal V]^0 \to H^1(\Gamma, A)$ given by $j - 1 \mapsto  t b_{1j}$. Also, define $$\Cer_\flat^A \in H_1(\Gamma, A) \otimes \wedge^2_A H^1(\Gamma, A)$$ as in Definition \ref{def: tropical ceresa}. Thus, when specialized to any point $x\in X$, the objects $N_A$, $\wedge^{2,1} N_A$, $p_A$, and $\Cer_\flat^A$ recover the corresponding objects for the corresponding metric graph $\Gamma_x =\Gamma_d(t, s_{ij})$, which we 
denote as $N_x$, $\wedge^{2,1} N_x$, $p_x$, and $\Cer_{\flat}^x$. 

    Suppose for contradiction that the order of $\Cer_{\flat}^x$ in $J^2(\Gamma_x)$ stays bounded as $x\in X$ varies. Taking the LCM, we have an integer $m \neq 0$ such that  $m\Cer_{\flat}^x = 0$ in $J^2(\Gamma_x)$ for all $x\in X$. Note that this implies $\wedge^{2,1}N_A^\ast (m\Cer_{\flat}^x)$ is congruent to 0 modulo $D(x)$ for all $x\in X$. Since $D$ and the coefficients of $\wedge^{2,1}N_A^\ast(m \Cer_{\flat}^A)$ are polynomials in $A$, Lemma \ref{lem:polynomial stuff} below shows that, after possibly increasing $m$, we have $\wedge^{2,1} N_A^\ast (m\Delta_\flat) \equiv 0 \pmod{D_N \cdot \wedge^2_AH_1(\Gamma, A) \otimes_A H^1(\Gamma, A)}.$ 
We conclude that $m \Cer_\flat^A$ lies in the image of $N_A$. We will use this to obtain a contradiction and complete the proof. 
   To do so, consider the image of $m \Cer_\flat^A$ under the simpler quotient $$\operatorname{pr}:  H_1(\Gamma,A) \otimes_A \wedge^{2}_A H^1(\Gamma,A)  \to H_1(\Gamma,A)\otimes_A \wedge_A^{2}   \frac{H^1(\Gamma) \otimes_\Z A}{\im N_A}.$$
   Note that $\operatorname{pr}$ vanishes on the image of $\wedge^{2,1}N_A$,
    so it suffices to show $m\operatorname{pr}(\Cer_{\flat}^A)$ is nonzero. Indeed, the $a_{12}$ coordinate of $\operatorname{pr}(\Cer_\flat^A)$ is $ t b_{12} \wedge (b_{01} + b_{02})$.   So we may suppose for contradiction that
 \begin{equation}\label{eq: contradiction}
    mt b_{12} \wedge (b_{01} + b_{02}) = \sum_{\substack{i < j \\  k < \l}} \rho_{ijk\l} N_A(a_{ij}) \wedge b_{k\l} \text{ in } \wedge^2_A H^1(\Gamma, A),
 \end{equation}
 where $\rho_{ijk\l}$ lies in $A$. Since the coordinates of $N_A(a_{ij})$ are homogeneous of degree 1, by discarding the higher-degree terms in $\rho_{ijk\l}$ we can assume that Eq. \ref{eq:contradiction} actually holds with $\rho_{ijk\l } \in \Z$. 
 Considering the coefficients of $s_{ij}$ on both sides, we see that $\rho_{ijk\l } = 0$ unless $(i, j) = (k, \l)$. 
 Thus our expression reduces to 
 \begin{align*}
         mt b_{12} \wedge (b_{01} + b_{02}) &= \sum_{i <j} \rho_{ij} N_A(a_{ij}) \wedge b_{ij} \\
         &= t\sum_{i < j} \rho_{ij} (b_{0i} - b_{0j} )\wedge b_{ij},
 \end{align*}
 or equivalently 
 \begin{align*}
   m  b_{12} \wedge (b_{01} + b_{02}) &=  \sum_{i < j} \rho_{ij} (b_{0i} - b_{0j} )\wedge b_{ij},
 \end{align*}
 with $\rho_{ij} \in \Z$.  Thus it suffices to show that\begin{equation}\label{eq:contradiction}
     b_{12} \wedge (b_{01} + b_{02}) \not\in \mathrm{Span}_{\Q} \set{(b_{0i} - b_{0j} )\wedge b_{ij} \,|\, i < j} \subset \wedge^2 H^1(\Gamma, \Q),
 \end{equation}
 or equivalently
\begin{equation}\label{eq:contradiction 2}
     b_{12} \wedge b_{01} \not\in \mathrm{Span}_{\Q} \set{(b_{0i} - b_{0j} )\wedge b_{ij} \,|\, i < j} \subset \wedge^2 H^1(\Gamma, \Q).
 \end{equation}

For this, we decompose $$\wedge^2 H^1(\Gamma, \Q) = \bigoplus_{i = 0}^{d-1} C_i,$$ where for $i > 0$, $C_i$ is the $\Q$-linear span of basis vectors of the form $b_{ij} \wedge b_{ik}$ or $b_{ij} \wedge b_{ki}$ or $b_{ji} \wedge b_{ik}$ or $b_{ji} \wedge b_{ki}$; and $C_0$ is the $\Q$-linear span of basis vectors of the form $b_{ij} \wedge b_{k\l}$ with $i < j < k < \l$. Note now that $$b_{0i} = \sum_{d > j > i} b_{ij} - \sum_{0 < j < i} b_{ji}.$$ In particular, $(b_{0i} - b_{0j} )\wedge b_{ij} \in C_i \oplus C_j$ for all $i$ and $j$. Since $b_{12} \wedge b_{01} \in C_1$, to obtain Eq. \ref{eq:contradiction 2} it is equivalent to show 
\begin{equation}\label{eq:contradiction 3}b_{12} \wedge b_{01} \not\in \mathrm{Span}_\Q \set{ (b_{01} - b_{0\l}) \wedge b_{1\l}\,| \l > 1}.\end{equation}
Finally, we project only to that part of $C_1$ spanned by $b_{1i} \wedge b_{1j}$ with $i < j < 4$. After this projection, the right-hand side of Eq. {eq:contradiction 3}] becomes the $\Q$-linear span of 
$$(b_{01} - b_{02}) \wedge b_{12} = (b_{13} - b_{23} ) \wedge b_{12} = -b_{12} \wedge b_{13} + b_{12} \wedge b_{23} \textrm{ and } (b_{01} - b_{03}) \wedge b_{13} = (b_{12} - b_{23}) \wedge b_{13} = b_{12} \wedge b_{13} + b_{13} \wedge b_{23}. $$
It is clear that $b_{12} \wedge b_{01} = b_{12} \wedge b_{13}$ does not lie in the span of these elements, proving [\ref{eq:contradiction 3}] and concluding the proof. \end{proof}
\begin{remark}
    The strategy of considering an $A$-valued invariant is also used in \cite{MR4736581} to deduce that their notion of tropical Ceresa class, defined using the Johnson homomorphism, is nontrivial (\emph{a priori}, possibly torsion) for $K_d$ with generic edge lengths.  
\end{remark}

\begin{lemma}\label{lem:polynomial stuff}
Let $A  =\Z[x_0, \ldots, x_n]$. 
    Suppose given polynomials $f, g \in A$ and a set $X \subset \Spec A$ of $\Z$-valued points, such that the $p$-adic closure of $X$ is $\Z_p^{n + 1}$ for all primes $p$. 
   If $f(x) \equiv 0 \pmod{g(x)}$ for all $x\in X$, then $f$ is an $A\otimes \Q$-multiple of $g$. 
\end{lemma}
\begin{remark}
    It is not true that $f$ is always an $A$-multiple of $g$; for instance, take $g = p$ and $f = x^p - x$. 
\end{remark}
\begin{proof}
We first note that if the condition of the lemma holds, then in fact $f(x) \equiv 0 \pmod{g(x)}$ for all $x\in \Z^{n+1}$. Indeed, suppose for contradiction that there is some $x\in \Z^{n+1}$ such that $f(x) \not\equiv 0 \pmod{g(x)}$. Then there exists a prime $p$ and an integer $k$ such that $p^k | g(x)$ and $p^k\nmid f(x)$. If we replace $x'$ by $x\in X$ such that $x' \equiv x \pmod {p^k}$, then $f(x) \equiv f(x') \pmod {p^k}$ and $g(x) \equiv g(x') \pmod {p^k}$.  

It therefore suffices to prove the special case of the lemma when $X = \Z^{n+1}$. We proceed by induction on $n$. 
In fact, we need the following stronger statement in the base case $n = 0$. 
\begin{claim}
 If $f, g \in \Z[t]$ are polynomials with $f(t) \equiv 0 \pmod{g(t)}$ for all $t\in \Z$, then there exists a constant  $N$ depending only on $\deg f$ such that $Nf$ is a $\Z[t]$-multiple of $g$. 
\end{claim}
\begin{proof}
By the division algorithm for polynomials over $\Q$, there exists $0\neq m\in \Z$ such that we can write
$$mf(t) = Q(t) g(t) + R(t)$$ where $Q$ and $R$ are polynomials with integer coefficients and $\deg R < \deg g$. For all  $t\in \Z$, we have $R(t) \equiv 0 \pmod {g(t)}$, and by considering order of growth this means $R(t) = 0$ for infinitely many $t \in \Z$. But then $R$ is the zero polynomial. 

Hence we have $$mf(t) = Q(t) g(t).$$ Write $f = n_f f_0$, $g = n_g g_0$, and $Q = n_Q Q_0$ for positive integers $n_f$, $n_g$, and $n_Q$, so that $f_0$, $g_0$, and $Q_0$ each has coefficients with gcd 1. Note the gcd of the coefficients of $Q_0 g_0$ is likewise 1, since $\mathbb F_p[t]$ is a domain for every prime $p$. In particular $m = n_gn_Q/ n_f$ and $f_0 = Q_0 g_0$. Assuming without loss of generality that $\gcd(n_g, n_f) = 1$, we have $n_f| n_Q$, so we can divide through by $n_Q/n_f$ and find $n_g f(t) = n_f Q_0(t) g(t)$. 

We therefore wish to put an upper bound on $n_g$ depending only on the degree of $f$. Note first that any $p|n_g$ satisfies $\deg f \geq p$ since the image of $f$ in $\mathbb F_p[t]$ is nontrivial with $p$ roots. Thus for any $p$, it suffices to show that a sequence $f_1, f_2, \ldots$ of polynomials in $\Z[t]$ with bounded degrees and nonzero images in $\mathbb F_p[t]$ cannot have $f_k(t) \equiv 0\pmod {p^k}$ for all $k \in \Z$. And indeed, by compactness of $\Z_p$ we could then obtain a polynomial $f_\infty(t) \in \Z_p[t]$ with $f_\infty (t) = 0$ for all $t\in \Z$, which is obviously absurd.
\end{proof}

Now we return to the proof of the lemma, which is by induction, and where we now know the base case $n = 0$. 
Consider the Taylor series expansion with respect to $x_n$: $$\frac{f(x_0, \ldots, x_n)}{g(x_0, \ldots, x_n)} = \sum_i x_n^i a_i(x_0, \ldots, x_{n-1}),$$ where $a_i$ are \emph{a priori} rational functions in $\Q(x_0, \ldots, x_{n-1})$. For any \emph{fixed} values of $x_0, \ldots, x_{n-1} \in \Z$, we know from the base case that $a_i(x_0, \ldots, x_{n-1}) = 0$ for $i \gg 0$, and for all $i$ the values of $Na_i(x_0, \ldots, x_{n-1})$ are integers for all $x_0, \ldots, x_{n-1} \in \Z^n$, where $N$ is some positive integer depending only on the $x_n$-degree of $f$.  Of course, $a_i(x_0, \ldots, x_{n-1}) = 0$ for $i \gg 0$ implies that it is true already once $i > \deg f$. So for all $i > \deg f$, $a_i$ is a rational function vanishing at all integral points of $\Z^n$ -- this implies $a_i = 0$ identically for $i > \deg f$. And by the inductive step, we have $Na_i \in \Z[x_0, \ldots, x_{n-1}]\otimes_\Z \Q$ for $i \leq \deg f$ (apply the lemma to the numerator and denominator of $Na_i$ and use that the values are integers for $x_0, \ldots, x_{n-1} \in \Z^n$). Thus $\frac{f(x_0, \ldots, x_n)}{g(x_0, \ldots, x_n)}$ is a finite sum of elements of $\Z[x_0, \ldots, x_n] \otimes_\Z \Q$, and this completes the proof of the lemma.
\end{proof}

\subsection{Models of plane curves}\label{subsec: models}

Let $R$ be a Henselian discrete valuation ring with uniformizer $\pi$ and finite residue field $k$.

Fix $d\geq 4$, and let $\l_0,\l_1, \l_2, \ldots, \l_{d-1}$ and $Q_{12}$, $Q_{13}, \ldots, Q_{(d-2)(d-1)}$ be linear and quadratic polynomials in $R[x, y, z]$, such that the images $\overline \l_i$ and $\overline Q_{ij}$ in $k[x, y, z]$  define smooth lines and quadrics in  $\mathbb A^3_k$ in general position.  This is possible as long as $\# k \gg d$. 

\begin{proposition}\label{prop: models of plane curves}
Let $s_{ij}$ be positive integers indexed by $0< i < j < d$, and let $t$ be a positive integer, 
satisfying $s_{ij} < 2\min_{0 < i' < j' < d} s_{i'j'}$ and $s_{ij} < t$ for all  $i$ and $j$. 
Consider a degree-$d$ plane curve of the form:
   $$C = C_{t, s_{ij}}(f)  \colon   \pi^t f +  \l_0\cdots\l_{d-1} + \sum_{0 < i < j < d} \pi^{s_{ij}} Q_{ij} \l_0 \cdots \hat\l_i \cdots \hat\l_j \cdots \l_{d-1} = 0$$
   over $R[1/\pi]$, where $f\in R[x, y, z]$ has degree $d$ and is not divisible by $\pi$.
   
Then $C$ is semistable in  the natural model defined by the above equation, and its reduction graph is $\Gamma_d(t, s_{ij})$, where the node 0 is the irreducible component $\overline \l_0 = 0$ of the special fiber. 
\end{proposition}
\begin{proof}
 It is easy to see that the natural model is smooth away from the points $\l_i \cap \l_j$ of the special fiber, with $0 \leq  i < j < d$. We will compute the local behavior at these points. 
    
    \begin{claim}
    If $P_1,\ldots, P_4\in R[x, y]$ are polynomials with $P_i(0, 0) \not\in (\pi)$, the curve cut out  by $$xy P_1(x, y) + \pi^axP_2(x, y) + \pi^b yP_3(x, y) + \pi^c P_4(x, y) = 0$$ is semistable at the origin of depth $\min( a + b, c)$. 
    \end{claim}
\begin{proof}[Proof of Claim]
    Let $S$ be the localization of $ R[x,y]$ at the maximal ideal $(x, y, \pi)$.  Then we can assume $P_1 = 1$ after replacing the other $P_i$ with elements of $S$. Factoring, our equation is 
    $$(x + \pi^b P_3)(y + \pi^a P_2) = \pi^{a+b} P_2P_3 - \pi^c P_4.$$
    Changing variables, it suffices to show that $$xy = \pi^n P$$ is semistable of depth $n$, where $P\in S$ is a unit. Indeed, let $y' = y P$. Then $\Spec S/(xy - \pi^n P)$ is \'etale over $\Spec R[x, y']/(xy' - \pi^n)$ via the map $y' \mapsto yP$.
\end{proof}    
Returning to the proof of the proposition, we will compute the local model of $C_{t, s_{ij}}$ near $\l_i \cap \l_j$. 
After changing coordinates, we can assume without loss of generality that $\l_i = x$ and $\l_j = y$, and we are in the affine chart $z = 1$. Suppose first that $i > 1$. 
Then we can write the equation defining $C_{t, s_{ij}}$ as 
$$xy P_1 +x \pi^{a}P_2 + y\pi^b P_3 + \pi^cP_4 $$
    where $P_i(0, 0) \not\in (\pi)$ and:
    \begin{align*}
        a &= \min_{\substack{0 < i' < j' < d\\ j = i' \text{ or }j' \\ i \neq i', j'}}\set{ s_{i'j'}} \\
        b &=\min_{\substack{0 < i' < j' < d\\ i = i' \text{ or }j' \\ j \neq i', j'}}\set{ s_{i'j'}}\\
        c &=\min \set{s_{ij}, t}
    \end{align*}
    where we interpret $s_{ij} = \infty$ if $i = 0$. 
    
     Under the assumptions on $s_{ij}$ and $t$, we conclude that the depth of intersection at $\l_i \cap \l_j$ will be $s_{ij}$ if $i \neq 0$, and $t$ if $i = 0$. The reduction graph of the special fiber is therefore exactly $\Gamma_d(t, s_{ij})$, with the vertex $i$ corresponding to the irreducible component $\overline \l_i = 0$ of the special fiber.  
    \end{proof}

\subsection{Infinite order}

\begin{proof}[Proof of Theorem \ref{introthm:plane curves}] 

Let $U = \P\Sym^d(K^3) \setminus  \{\mathrm{Disc} = 0\}$ be the base space for the family of smooth degree $d$ plane curves over $K$. 
Let $\mathcal{J} \to U$ be the corresponding family of Jacobians. For $u \in U(K)$, let $TJ_u$ denote the adelic Tate-module of the correpsonding Jacobian $J_u$. By a general theorem of Zywina \cite[Theorem 1.1]{Zywina}, there is an integer $\kappa \geq 1$ such that for a density 1 subset $W \subset U(K)$ (where $U(K)$ is ordered by height), the image of the Galois representation $\rho_u \colon G_K \to \mathrm{Aut}(TJ_u) \simeq \mathrm{GSp}_{2g}(\hat\Z)$ has index at most $\kappa$ in the geometric monodromy group $\rho_\mathcal{J}(\pi_1(U)) \subset \mathrm{GSp}_{2g}(\hat\Z)$. For the family of degree $d$ plane curves, the group $\rho_\mathcal{J}(\pi_1(U))$ is an open (finite index) subgroup of $\mathrm{GSp}_{2g}(\hat\Z)$ \cite{LandesmanEtAl}. 

Fix a sufficiently large prime $\wp$ of $K$ such that elements $\l_0, \ldots, \l_d$ and $Q_{12}, \ldots, Q_{(d-2) (d-1)}$ all exist as in \S\ref{subsec: models} with $R = \O_{\wp}$ the $\wp$-adic completion of $\O_K$. (We add one more line $\l_d$ compared to the setup of \S\ref{subsec: models}.) Without loss of generality, we may assume the $\l_i$ and $Q_{ij}$ all have coefficients in $\O_{K, (\wp)} \subset \O_\wp$. 
By Lemma \ref{lem:combinatorics},
 we may choose integers $s_{ij}$ for $ 0 < i < j < d$ and $t$ satisfying the conditions in the statement of Proposition \ref{prop: models of plane curves} such that $N \coloneqq N(t, s_{ij})$  is very large compared to both $\kappa$ and $d$. It follows that there exists a prime $\l$ and an element $\lambda\in \Z_\l^\times$ such that $\lambda \not\equiv 1\pmod{\frac{N}{\gcd(2d,N)}\Z_\l}$ and $\lambda$ lies in the image of $\rho_{u,\l}: G_K \to \mathrm{Aut}(T_\l J_u) \simeq \mathrm{GSp}_{2g}(\Z_\l)$
 for any $u \in W$. 

Next, we define $V\subset U(K)$ to be the positive-density set of $u\in U(K)$ such that $C_u$ has the form
   $$C_u \colon  \pi^Mf +  \pi^t \l_d^d +  \l_0\cdots\l_{d-1} + \sum_{0 < i < j < d} \pi^{s_{ij}} Q_{ij} \l_0 \cdots \hat\l_i \cdots \hat\l_j \cdots \l_{d-1} = 0,$$
   where $M > t$, $\pi\in \O_\wp$ is a uniformizer and $f(x,y,z) \in \O_{K, (\wp)}[x,y,z]$ is an arbitrary degree $d$ form. 

   Let $u\in V\cap W$ be a point,  and let $e \in \CH_0(C_{u, \overline K})$ be a $2g-2$-th root of the canonical divisor, defined over some number field $K'/K$.    We claim that $\AJ_{(C_u^3)_{K'}, \l} \Delta_e$ is nontorsion. Since the Jacobian of $C_u$ is necessarily Hodge-generic (as $u $ lies in $W$), this implies that $[\Delta_C]$ is non-zero by Corollary \ref{cor: hodge generic}.
   
   To check that $\AJ_{(C_u^3)_{L}, \l}$ is non-torsion,  let us first write $\l_d \cap C_u = \sum_{i = 1}^d P_i$, with  $P_i$ defined over some number field $K_i$. 
      Let $L$ be the compositum of $K'$ with all the $K_i$; then it suffices to show that $\AJ_{(C_u^3)_{L}, \l} (\Delta_e) $ is nontorsion. Note that $\omega_C \simeq \O_C( d- 3) = (d - 3) \sum_{i = 1}^d P_i$, so  
 by Lemma \ref{lem:Rawson lemma for AJ},  it suffices to show that $\AJ_{(C_u^3)_{L}, \l}\left(\sum _{i = 1}^d \Delta_{P_i}\right)$ is nontorsion in $H^1(G_{L}, H^3((C_u^3)_{ \overline K}, \Z_\l(2)))$. However, the class $\sum_{i = 1}^d \Delta_{P_i}$ is already defined over $K$. Since the restriction map $H^1(G_K,  H^3((C_u^3)_{ \overline K}, \Z_\l(2))) \to H^1(G_{L},  H^3((C_u^3)_{ \overline K}, \Z_\l(2)))$  has torsion kernel, it is enough to show that $\AJ_{C_u^3, \l} (\sum _{i = 1}^d \Delta_{P_i})$ is nontorsion in $H^1(G_K,  H^3((C_{u}^3)_{\overline K}, \Z_\l(2)))$. For this, we note that the torsion in this Galois cohomology group is identified with $H^0(G_K, H^3_\et((C_u^3)_{\overline K}, \Q_\l/\Z_\l(2)))$, and for any $g\in G_K $ with $\rho_{u, \l} (g) = \lambda$, we see by the K\"unneth formula that $g$ acts as $\lambda$ on $H^2_\et((C_u^3)_{\overline K}, \Q_\l/\Z_\l(2)).$ (Here we also used that $g$ has image $\lambda^2$ under the $\l$-adic cyclotomic character.) Hence the torsion in $H^1(G_K, H^3_\et((C_u^3)_{\overline K}, \Z_\l(2)))$ is annihilated by $\lambda - 1$. So to prove our claim, it suffices to show that $\AJ_{(C_u^3)_L,\l} (\sum_{i = 1}^d \Delta_{P_i})$ is not annihilated by $\lambda - 1$. 

 Fix an extension of $\wp$ to $L$, which we abusively continue to denote by $\wp$.  Modulo $\wp$, all the points $P_i \in C_u(L)$ have smooth reduction lying on the component  $\overline \l_0 = 0$ of the special fiber. By Proposition \ref{prop: models of plane curves},  
 the reduction graph for $C_u$ over $L_\wp$ is $\Gamma_d(e_\wp t, e_\wp s_{ij})$, where $e_\wp$ is the  ramification degree of $L_\wp/K_\wp$. By Remark \ref{rmk:scaling invariant} and Theorem \ref{thm: main local result} (and the choice of $t, s_{ij}$ above),  we conclude that the $\l$-part of  $N/\gcd(2,N)$ divides the order of 
 $\AJ_{(C_u^3)_{L_\wp},\l}(\Delta_{P_i})$ for all $i$. In particular, the $\l$-part of  $N/\gcd(2d,N)$ divides the order of $\AJ_{(C_u^3)_L,\l} (\sum_{i = 1}^d \Delta_{P_i})|_{L_\wp}$. Hence $\AJ_{(C_u^3)_L,\l} (\sum_{i = 1}^d \Delta_{P_i})$ cannot be annihilated by $\lambda - 1$, by our choice of $N$.
\end{proof}

\section{Application 2: $S_4$-curves}\label{sec: S4 curves}
Let $T = \P^1_\Q \setminus \{0,1,4,\infty\}$. For a number field $K\subset \mathbb C$ and a point $t \in T(K)$, consider the smooth plane quartic curve over $K$
\[C_t \colon x^4 + y^4 + z^4 + (t - 2)(x^2y^2 + x^2z^2 + y^2z^2) = 0.\]
The group $S_4 \simeq S_3 \rtimes C_2^2$ acts on $C_t$, with $S_3$ permuting coordinates and $C_2^2 \simeq \{\pm 1\}^3/\{\pm 1\}$ scaling coordinates.

The Jacobian $J_t = \Jac(C_t)$ is related to the elliptic curve 
 \[E_t \colon y^2  = x (x +t -4) (x -t^2 + 5t - 4)\]
 in the following way.

\begin{lemma}\label{lemma: Jacobian is isogenous to E^3}
Let $Q = (0,0)$, $P = (4-t,0)$, and $R = (t^2 - 5t + 4,0)$ be the three points of order $2$ on $E_t$. Then $\Jac(C_t) \simeq E_t^3/G$ where $G$ is the subgroup generated by $(P,R,R), (R,P,R)$, and $(R,R,P)$. 
\end{lemma}
\begin{proof}
        This is a special case of Proposition 15 in  \cite{HoweLeprevostPoonen}.
\end{proof}

Let $\mathrm{std}$ denote the standard three-dimensional irreducible representation of $S_4$ (with coefficients in $K$).

\begin{lemma}\label{lem: S4 rep}
    As $S_4$-representations, we have $H^0(C,\Omega_C) \simeq \mathrm{std} \otimes \mathrm{sgn}$.  
\end{lemma}
\begin{proof}
    Let $C = C_t$ and $W:= H^0(C,\Omega_C)$. Both conjugacy classes of involutions $\sigma$ in $S_4 \subset \mathrm{Aut}(C)$ have four fixed points. Hence the quotient $C/\sigma$ has genus $1$, by Riemann-Hurwitz, and $\mathrm{Tr}(\sigma|W) = -1-1 + 1 = -1$. The only three dimensional representation of $S_4$ with this property is $\mathrm{std} \otimes \mathrm{sgn}$. 
\end{proof}

\begin{lemma}\label{lem: hodge structure isomorphism}
    As Hodge structures, we have $(\wedge^3H^1(C_t))^{S_4} \simeq \Sym^3 H^1(E_t)$.
\end{lemma}
\begin{proof}
It follows from Lemma \ref{lem: S4 rep} that $H^1(C_t) = W\otimes H^1(E_t)$, where $H^1(E_t)$ carries the Hodge structure and $W  =  \mathrm{std} \otimes \mathrm{sgn}$ carries the $S_4$-action. By \cite[Exercise 6.11(c)]{MR1153249}, we have 
$$\wedge^3 (H^1(E_t) \otimes W) = \Sym^3 H^1(E_t) \otimes \wedge^3 W \oplus \mathbb S_{(2, 1)} H^1(E_t) \otimes \mathbb S_{(2, 1)} W,$$ where $\mathbb S_{(2, 1)}$ is the Schur functor. We compute (for instance, in Magma \cite{Magma}) that $(\mathbb S_{(2, 1)} W)^{S_4} = 0$ and $(\wedge^3 W)^{S_4}$ is one-dimensional, giving the lemma.
\end{proof}

One canonical divisor on $C_t$ is $C_t \cap \{x + y + z = 0\} = 2(P_1 + P_2)$, where $P_1 = [\omega \colon \omega^2 \colon 1]$ and $P_2 = [\omega^2 \colon \omega \colon 1]$ for a primitive cubic root of unity $\omega$. Thus, $\frac12(P_1 + P_2) \in \Pic^1(C) \otimes \Q$ is a fourth root of the canonical class. 

\usetikzlibrary{decorations.markings}
\begin{lemma}
Let $\l$ be a prime and suppose that the elliptic curve $E_t$ does not have complex multiplication. If $$\AJ_{C_t^3, \l} (\Delta_{P_1} + \Delta_{P_2}) \in H^1(G_K, H^3_\et((C_t^3)_{\overline K},\Z_\l(2)))$$ is non-torsion, then the class $[\Delta_{C_t}]\in \Gr_1(C_t^3) \otimes \Q$ is non-zero.  
\end{lemma}
\begin{proof}
Let $C=C_t$. By Lemma \ref{lem:Rawson lemma for AJ} and the discussion above, that $\AJ_{C^3, \l} (\Delta_{P_1} + \Delta_{P_2})$ is non-torsion implies $\AJ_{(C^3)_L, \l} (\Delta_{e_0})$ is non-torsion, where $e_0$ is a fourth root of the canonical class  defined over some number field $L$. This in turn implies that the image of the class $\Delta_C \in \CH_1(C^3) \otimes \Q$ from Lemma \ref{lem: canonical divisor descent} under the $\Q_\ell$-linear Abel-Jacobi map is non-zero. Now let $G = \mathrm{Aut}(C)$ and note that by Lemma \ref{lem: canonical divisor descent}, the class $\Delta_C$ is $G$-invariant. Thus, the claim follows from Proposition \ref{prop: BST lemma} if we show that the $G$-invariant sub-Hodge structure of $\ker(\wedge^3 H^1(C) \to H^1(C)(-1)) \simeq H^3(J)_{\mathrm{prim}}$ is irreducible and has non-zero $(3,0)$-component.  This follows from Lemma \ref{lem: hodge structure isomorphism}; see also \cite[Lemma 2.6]{BST}.
\end{proof}
\begin{proposition}\label{prop: odd p-power criterion}
Let $t \in T(K)$ for $K$ a number field, and let $\wp$ be a prime of $K$ of odd residue characteristic  such that $v_\wp(t) > 0$. Let $Z_t:= \Delta_{P_1} + \Delta_{P_2} \in \CH_1(C_t^3)$. Then  $\AJ_{C^3,2}(Z_t)$ has either infinite order, or  order divisible by $8$. 
\end{proposition}
\begin{proof}
Without loss of generality, we may assume $K\supset \Q(\sqrt{-3})$, 
so that each  $\Delta_{P_i}$ is individually defined over $K$. The curve $C_t$ has a natural semistable model 
 over the ring of integers of the completion $\O_\wp\subset K_\wp$.
A bit of algebra shows that the special fiber is  
 is a union of four lines in general position:
    \[(x + y + z) (x + y - z) (x - y - z) (x - y + z) = 0.\]
    We label these lines as $\l_0$, $\l_1$, $\l_2$, $\l_3$. 
    Note that $P_1$ and $P_2$ reduce to smooth points on $\l_0$, even when the residue characteristic of $\wp$ is 3 (in which case they reduce to the same smooth point). The dual graph  is then the complete graph $\Gamma = K_4$ on 4 vertices, equipped with the metric $\mu$ assigning to all edges the length $v_{\wp} (t)$. Label the vertices of $\Gamma$ as $i$ (corresponding to $\l_i$) for $0\leq i \leq 3$ with the natural ordering, and label the edges as $ij$ for $0 \leq i < j \leq 3$, with $s(ij) = i$ and $t(ij) = j$; see Figure \ref{fig:K4}. 

    In light of Theorem \ref{thm: main local result}, it suffices to show that $\Cer_0 \in J^2(\Gamma)$ has torsion order a multiple of 16. By Remark \ref{rmk:scaling invariant}, we can assume without loss of generality that the metric gives all edges unit length, and now we will compute the torsion order of $\Cer_0$ by an  explicit calculation.

    \begin{figure}
    \centering
    \begin{tikzpicture}[font=\scriptsize]
\begin{scope}[ thick,decoration={
    markings,
    mark=at position 0.5 with {\arrow{>}}}
    ] 
    \draw[postaction={decorate}]  (2, 1.17) -- node[right]{$01$}(2,3.46);
    \draw[postaction={decorate}] (2, 3.46) -- node[left]{$12$} (0,0);
    \draw[postaction={decorate}]  (0,0)-- node[below]{$23$}(4,0);
  \draw[postaction={decorate}]  (2,1.17) -- node[below right]{$02$} (0,0);
    \draw[postaction={decorate}]  (2,1.17) -- node[below left] {$03$} (4,0);
    \draw[postaction={decorate}]  (2,3.46) -- node[above right]{$13$}(4,0);
\end{scope}
\begin{scope}
    \tikzstyle{every node}=[circle, draw, fill=black!50,inner sep=0pt, minimum width=4pt]
     \draw
        (0, 0) node[label = left:$2$] (2) {}
        
        (4, 0) node[label = right:$3$] (3){}
        (2, 3.46) node[label = above:$1$] (1){}
        (2, 1.17) node[label = above right:$0$] (0){};
\end{scope}
    \end{tikzpicture}
    \caption{\label{fig:K4}}
\end{figure} 
Take  $\mathcal T = \set{01, 02,03}$. A basis for $H^1(\Gamma, \Z)$ is $\set{b_{12}, b_{13}, b_{23}}$, and a basis for $H_1(\Gamma, \Z)$ is $\set{a_{12}, a_{13}, a_{23}}$. Monodromy $N \colon H_1(\Gamma) \to H^1(\Gamma)$ sends $a_{12} \mapsto b_{12} - b_{02} +b_{01} = 3b_{12} + b_{13} - b_{23}$, etc. In coordinates, we have $$N = \begin{pmatrix} 3 & 1 & -1 \\ 1 & 3 & 1 \\ - 1 & 1 & 3\end{pmatrix}.$$ 
The induced map $ \wedge^{2,1} N$
is given in coordinates by the following $9\times 9$ matrix.
\begin{equation}
\resizebox{.95\textwidth}{!}{
$\begin{array}{c|ccccccccc}& a_{12} \wedge a_{13} \otimes b_{12} & a_{12} \wedge a_{13} \otimes b_{13} & a_{12} \wedge a_{13} \otimes b_{23} & a_{12} \wedge a_{23} \otimes b_{12} & a_{12} \wedge a_{23} \otimes b_{13} & a_{12} \wedge a_{23} \otimes b_{23} & a_{13} \wedge a_{23} \otimes b_{12} & a_{13} \wedge a_{23} \otimes b_{13} & a_{13} \wedge a_{23} \otimes b_{23} \\
\hline \\
a_{12} \otimes b_{12} \wedge b_{13} & -3 & 1 & 0 & -1 & - 1& 0 & 0 & 0 & 0 \\
a_{12} \otimes b_{12} \wedge b_{23} & -1&0&1&-3&0&-1&0&0&0\\
a_{12} \otimes b_{13} \wedge b_{23} &0 &-1&3 &0&-3&1&0&0&0\\
a_{13} \otimes b_{12} \wedge b_{13} & 1 & -3&0&0&0&0&-1&-1&0\\
a_{13} \otimes b_{12} \wedge b_{23} &-1&0&-3&0&0&0&-3&0&-1\\
a_{13} \otimes b_{13} \wedge b_{23}&0 &-1&-1&0&0&0&0&-3&1\\
a_{23} \otimes b_{12} \wedge b_{13}&0&0&0&1&-3&0&3&-1&0\\
a_{23} \otimes b_{12} \wedge b_{23}&0&0&0&-1&0&-3&1&0&-1\\
a_{23} \otimes b_{13} \wedge b_{23}&0&0&0&0&-1&-1&0&1&-3
\end{array}$}\end{equation}
Computing the Smith normal form, we find that $J^2(\Gamma) =\mathrm{coker}(\wedge^{2,1} N) \simeq (\Z/4)^4 \times \Z/32$. 
Since $\wedge^{2,1} N$ is injective, the order of $\Cer_0$ in $J^2(\Gamma)$ is determined by the denominators of $(\wedge^{2,1} N)^{-1} \Cer_0$.  We have 
\begin{align*}
    \Cer_0 &= 
    \sum_{\alpha\in \set{12,13,23}} a_\alpha \otimes b_\alpha \wedge (p_{s(\alpha)} + p_{t(\alpha)}),
\end{align*}
with \begin{align*}
    p_1 &= b_{01} = b_{12} + b_{13} \\
    p_2 &= b_{02} = -b_{12} + b_{23} \\
    p_3 & = b_{03} =-b_{13} -b_{23}.
\end{align*}
Hence
\begin{align*}
    \Cer_0 &= a_{12} \otimes b_{12} \wedge (p_1 + p_2) + a_{13} \otimes b_{13} \wedge (p_1 + p_3) + a_{23} \otimes b_{23} \wedge(p_2 + p_3) \\
    &= a_{12} \otimes b_{12} \wedge b_{13} + a_{12} \otimes b_{12} \wedge b_{23}  - a_{13} \otimes b_{12} \wedge b_{13} - a_{13} \otimes b_{13} \wedge b_{23} \\ &\hspace{0.2cm} + a_{23} \otimes b_{12} \wedge b_{23} + a_{23} \otimes b_{13} \wedge b_{23}.
\end{align*}
In coordinates, this gives 
$$\Cer_0 = \begin{pmatrix}
    1 & 1 & 0 & -1 & 0 & -1 & 0 & 1 & 1
\end{pmatrix},$$ 
and one computes $$(\wedge^{2,1}N)^{-1} \Cer_0 = \frac{1}{16}\begin{pmatrix}
    -3&3& 1&-3&-1&-3& 1& 3&-3
\end{pmatrix},$$
showing that $\Cer_0$ has order $16$, as desired. 
\end{proof}

 To prove that $Z_t$ is (often) of infinite order, we exploit the  Galois action on $2$-adic cohomology $V_t:= H^3((C^3_t)_{\bar{K}},\Z_2(2))$. 

\begin{lemma}\label{lem: scalar for the win}
    Suppose $\lambda \in \Z_2^\times$ is such that $\lambda I \in \GL_2(\Z_2)$ is in the image of  $G_K \to \GL(T_2E_t) \simeq \GL_2(\Z_2)$, and  $\lambda \notin 1 + 8\Z_2$.  Then if $\AJ_{C^3, 2}(Z_t)$ is torsion, its order is not divisible by 8.
\end{lemma}

\begin{proof}
   It is enough to show that there is no torsion element of order a multiple of $8$ in $H^1(G_K, V_t)$. For this, it is enough to show that there is no element of order $8$ in $H^0(\Q, V_t \otimes \Q/\Z)$, and hence that there exists $g \in G_K$ that acts on $V_t$ via the given scalar $\lambda$. By Lemma \ref{lemma: Jacobian is isogenous to E^3}, we have $H^1((C_t)_{\bar\Q},\Z_2(1)) \simeq H^1((E^3_t)_{\bar \Q}, \Z_2(1))$.   Since $g$ acts on the latter by $\lambda$, by the K\"unneth formula it acts on $V_t$ by $\lambda$ as well (keeping in mind the Tate twists).
\end{proof}

\begin{corollary}\label{cor: non-vanishing S4 curves}
Suppose $t \in T(K)$ is not of the form $m/n$ where $m \in \O_K$ is supported on  primes above $2$ and $0 \neq n \in \O_K$ is coprime to $m$. Suppose also that there exists $\lambda\not\in 1 + 8 \Z_2$ with $\lambda I $ in the image of $G_K \to\GL_2(T_2 E_t)$. Then the class $[\Delta_{C_t}] \in \Gr_1(C_t^3) \otimes \Q$ is non-zero.    
\end{corollary}
\begin{proof}
    Follows from Proposition \ref{prop: odd p-power criterion} and Lemma \ref{lem: scalar for the win}.
\end{proof}

We may now give the proof of our second main result stated in the introduction.

\begin{proof}[Proof of Theorem \ref{thm: intro S4 curves}]
As $100\%$ of $t \in \P^1(K)$ have at least one finite prime $v$ not above $2$ such that $v(t) > 0$, we may assume that $t$ has this property, and hence we may apply Proposition \ref{prop: odd p-power criterion}. By Corollary \ref{cor: non-vanishing S4 curves}, it is enough to show that for $100\%$ of $t$, the scalar $-1$ is in the image of the $2$-adic Galois representation of $E$. Now, the mod $2$ Galois representation $\rho_{E_t,2}$ is contained in $\Gamma(2) := \ker(\GL_2(\Z_2) \to \GL_2(\Z/2\Z))$.  We claim that for $100\%$ of $t \in K$, the image of $\rho_{E_t,2}$ is equal to $\Gamma(2)$. Since $\Gamma(2)$ contains the scalar $-1$, this will finish the proof. 

The $j$-invariant of $E_t$ is degree $6$ in $t$ and the $j$-map $X(2) \to X(1) \simeq \P^1$ is also degree $6$. Hence the map $\P^1_t \to X(2)$ induced by the family $E_t$ (with the basis $(0,0),(-t+4,0)$ of $E_t[2]$) is an isomorphism.  Now suppose that $t \in T(K)$ is such that $H      :=\im(\rho_{E_t,2})$ is strictly smaller than $\Gamma(2)$. We consider two cases, based on whether $\Gamma(2) = \pm H$ or not. In other words, we condition on whether the morphism of (coarse) modular curves $\pi_H \colon X_H \to X(2)$ induced by the inclusion $H \subset \Gamma(2)$ is an isomorphism or not. 

If $\Gamma(2) \neq \pm H$, then since $X_H$ is a ramified cover of $X(2) \simeq \P^1$, the rational points in the image of $\pi_H$ are thin (in the sense of Serre) and hence form a density $0$ subset of $X(2)(K) \subset \P^1(K)$. For this argument, we may replace $H$ by a maximal proper subgroup of $\Gamma(2)$ containing $H$, in which case the index of $H$ in $\GL_2(\Z_2)$ is bounded \cite[Lemma 3.3]{RouseDZB}. Thus, there are only finitely many possibilities for the curve $X_H$ and the rational points $t \in \P^1(K)$ falling in this case belong to a finite union of density $0$ subsets, which is therefore itself density $0$. 

It remains to consider the second case where $\Gamma(2) = \pm H$. From the \href{https://beta.lmfdb.org/ModularCurve/Q/2.6.0.a.1/}{LMFDB} we see that there are four possibilities for $H$, two of level $4$ and two of level $8$. Away from cusps and elliptic points, $X_H \simeq \P^1_t$ is a {\it fine} moduli space of elliptic curves with $H$-level structure, carrying a family $E'_t$ of elliptic curves over it. It follows that there is a non-zero squarefree polynomial $g(t) \in \Q[t]$ such that $E_t$ is the $g(t)$-th quadratic twist of $E'_t$. The polynomial $g(t)$ is not $1$ since there are examples of $t$ such that $\im(\rho_{E_t,2}) = \Gamma(2)$ (e.g.\ $t = 11/23$, as reported \href{https://www.lmfdb.org/EllipticCurve/Q/6072/l/2}{here}). One can check that, for all four groups $H$, the polynomial $g(t)$ is non-constant; it is enough to sample from the LMFDB elliptic curves $E$ over $\Q$ with exact $2$-adic Galois image $H$ (there are many) and compare with the corresponding curve $E_t$.  Thus,  $g(t)$ is non-constant and $\im(\rho_{E_t,2}) = H$ if and only if $t$ is in the image of the map $\pi(K) \colon C(K) \to \P^1_t(K)$, where $C$ is the hyperelliptic curve $y^2 = g(t)$ and $\pi \colon C \to \P^1_t$ is the natural double cover. As before, the set $\pi(C(K))$ is thin in $\P^1_t(K)$ and hence has density zero. Since there are only finitely many such $H$, this concludes the proof.   
\end{proof}

\section{Connections to L-functions}\label{sec: L-functions}
\subsection{Beilinson--Bloch conjecture}
Proposition \ref{prop: BST lemma} relates $\Gr_1(X)$ to the largest sub-Hodge structure of $H^{2d-3}(X) \simeq H^3(X)$ containing $H^{3,0}(X)$. Over number fields, Bloch's coniveau refinement of the Beilinson-Bloch conjecture makes this idea more precise. We specialize the conjecture to the situation that concerns us; see \cite{BlochConiveau} for details. 

\begin{conjecture}[Bloch]\label{conj: Bloch}
Let $X$ be a smooth projective threefold over a number field $K \subset \mathbb{C}$. Let $\epsilon \in \CH^3(X^2)$ be an idempotent correspondence such that $\epsilon H^3(X_{\overline{K}},\Q_\l(2))$ is an irreducible $G_K$-representation and  $\epsilon H^{3,0}(X) = H^{3,0}(X)$.  Then $\Gr_1(X)$ is finitely generated, the completed $L$-function $L(\epsilon H^3(X),s)$ has analytic continuation and function equation around $s \mapsto 4-s$, and the rank of $\Gr_1(X)$ is equal to $\mathrm{ord}_{s = 2}L(\epsilon H^3(X),s)$.    
\end{conjecture}

\begin{example}
    Suppose $X = A$ is a Hodge-generic principally polarized abelian threefold over $K$. We may take for $\epsilon$ the projector corresponding to the submotive $\mathfrak{h}^3_{\mathrm{prim}}(A) \subset \mathfrak{h}^3(A)$; see K\"unneman \cite{Kunnemann}. Then Bloch's conjecture predicts
    \[\mathrm{rk}\, \Gr_1(A) \stackrel{?}{=} \mathrm{ord}_{s = 2}L(H^3_\mathrm{prim}(A),s),\]
    where $H^3_\mathrm{prim}(A)$ is the 14-dimensional  $\coker(H^1(A)(1) \hookrightarrow H^3(A))$. (The inclusion is cup product with the  polarization.)
    
\end{example}

\begin{example}
    Suppose $X = C^3$, for a curve $C$ of genus $g > 2$, and suppose that $C$ is Hodge generic. Then we may take for $\epsilon$ the projector corresponding to the motive $\ker(\wedge^3 \mathfrak{h}^1(C)(2) \to \mathfrak{h}^1(C)(1))$, and the prediction is
        \[\mathrm{rk}\, \Gr_1(C^3) \stackrel{?}{=} \mathrm{ord}_{s = 2}L(H^3_\mathrm{prim}(J),s),\]
        where $J = \Jac(C)$.
        
\end{example}

The examples above involve $L$-functions of very large degree, that we currently know very little about. If we drop the Hodge generic assumption, then we encounter more familiar $L$-functions, as in the following example. 

\begin{example}\label{ex: symmetric cube elliptic curve}
    Let $E$ be an elliptic curve $E$ over $K$ without complex multiplication and let $X = E^3$. The submotive $\Sym^3\mathfrak{h}^1(E) \subset \mathfrak{h}^1(E)^{\otimes 3} \subset \mathfrak{h}^3(X)$ has irreducible $\ell$-adic realizations and Hodge numbers $(1,1,1,1)$. Applying Conjecture \ref{conj: Bloch} to the corresponding idempotent gives the prediction
    \[\mathrm{rk}\, \Gr_1(E^3) \stackrel{?}{=} \mathrm{ord}_{s = 2}L(\Sym^3(E),s).\] When $K = \Q$, the $L$-function $L(\Sym^3(E),s)$ is known to have analytic continuation and functional equation \cite{KimShahidi}. The predicted equality was studied empirically by Beuhler--Schoen--Top \cite{BST}, and we consider this in more detail below.  

\end{example}

\subsection{Symmetric cube $L$-functions for elliptic curves}

Let $E$ be an elliptic curve over $\Q$ without complex multiplication. The  Griffiths group $\Gr_1(E^3)$ is conjecturally finitely generated. By Example \ref{ex: symmetric cube elliptic curve}, the Beilinson-Bloch conjectures predict that its rank equals the order of vanishing of the symmetric cube $L$-function  $L(\Sym^3E,s)$ at $s = 2$. 

The root number of $L(\Sym^3E,s)$ can be computed in terms of local data and we (naively) expect it to equal $-1$ for $50\%$ of elliptic curves $E$ over $\Q$, ordered in any reasonable way. Thus, for ``random'' elliptic curves $E/\Q$, we expect $\Gr_1(E^3)$ to have positive rank $50\%$ of the time (and we expect that $50\%$ of the time the rank should equal $1$). The data collected in \cite{MartinWatkins} gives evidence towards these predictions.

However, if $E^3$ is isogenous to a Jacobian of a genus three plane curve, we should expect (without any further information) that $\Gr_1(E^3)$ has rank at least $1$, regardless of its root number. If $E^3$ is isogenous to such a Jacobian, then there must be an $n \geq 2$ and a maximal isotropic subgroup of $E[n]$ which is not a product of isotropic subgroups in each factor; see \cite{HoweLeprevostPoonen}.  From \cite[Proposition 15]{HoweLeprevostPoonen}, we see that in the simplest case $n = 2$, $E$ must have full $2$-torsion, i.e.\ $E[2](\Q) = (\Z/2\Z)^2$. However, full $2$-torsion  only guarantees that a certain {\it quadratic twist} of $E^3$ is isogenous to a genus three Jacobian. The formulas in {\it loc.\ cit.\ } give the following quadratic twist of the Legendre family
\[E_u \colon (u+3)y^2 = x(x-1)(x-u).\]
This is exactly the family $E_t$ from Section \ref{sec: S4 curves}, where $t = 1-u$. We see that the family $E_t$ is the simplest family of elliptic curves with a ``marked'' element of $\Gr_1(E^3)$.  By Theorem \ref{thm: intro S4 curves}, we deduce that   $\Gr_1(E^3_u)$ has rank at least $1$, for $100\%$ of $u \in \Q$. This is Corollary \ref{cor: C intro} from the introduction.

By Conjecture \ref{conj: Bloch}, we therefore expect that $L(\Sym^3E_u,s)$ has analytic rank $1$ for $100\%$ of $u \in U$. This can be empirically tested in Magma, however as the conductor of $E_u$ grows, it becomes burdensome to approximate the central value $L(\Sym^3E_u,2)$ even to a precision of 1 decimal place. We computed that among the 173 values $u \in \Q\setminus \{0,1,-3\}$ of height at most $40$, with conductor of $E_u$ at most $10^{12}$, and with root number of $L(\Sym^3E_u,s)$ equal to $+1$, {\it all} 173 of these symmetric cube $L$-functions appear to vanish at the central point. This suggests that perhaps the algebraic cycle $[\Delta_{C_t}] \in \Gr_1(C_t^3)$ considered in the previous section is in fact {\it always} infinite order, even when $t$ has the form $\pm 2^{n}/m$ for integers $n \geq 1$ and $m \geq 1$, i.e.\ is one of the  values  excluded in Corollary \ref{cor: non-vanishing S4 curves}.

It would be worthwhile to push these computations further, both to see whether  $L(\Sym^3E_u,2)$ is ever non-zero and also to give more evidence for this instance of the Beilinson-Bloch conjecture. Of course, if one finds an example where $L(\Sym^3E_u,2) \neq 0$, then one should try to prove that the corresponding class $[\Delta_{C_t}] \in \Gr_1(C_t^3)$ is torsion. If not, then one should try to prove that the modified diagonal cycle is nowhere torsion in the family of all $S_4$-curves. 

\section{Expectations and  other results in the literature}\label{sec: expectations}

To end this article, we discuss general expectations for the vanishing of $[\Delta_C]$ in  families of curves, which will help put our results in context.

For generic enough multi-parameter families over a number field, such as in Theorem \ref{introthm:plane curves}, we certainly expect that the true proportion of curves with non-zero $[\Delta_C]$ is $100\%$. However, the methods of \cite{ShnidmanSweeting} seem not strong enough to prove such statements without additional inputs. The recent result of Gao-Zhang \cite{GaoZhang} establishes a Northcott property for the Beilinson-Bloch height of $\Delta_C$ (thought of as a function on $\mathcal{M}_g$).  More precisely, it satisfies a Northcott property when restricted to a certain mysterious open subset $\mathcal{M}^{\mathrm{ample}} \subset \mathcal{M}_g$. This is very strong evidence towards the $100\%$ expectation, and indeed it proves it for the universal family over $\mathcal{M}_g$, whenever $\mathcal{M}_g$ is rational (since $100\%$ of rational points live off of any proper closed subscheme of $\P^n$).  For $g \geq 24$,  $\mathcal{M}_g$ is of general type and the Zariski closure of the rational points $Z = \overline{\mathcal{M}_g(\Q)}$ is expected to be a proper closed subvariety of $\mathcal{M}_g$. In this case, one has to grapple with the possibility that $Z$  lies in the complement of $\mathcal{M}^\mathrm{ample}_g$!

The concept of unlikely intersections is relevant to this general question. For example, consider a $1$-parameter family $C \to T \subset \P^1_{\mathbb{C}}$ of smooth genus $g \geq 3$ curves. For $t \in T(\mathbb{C})$, we write $C_t$ for the specialization of $C$ at $t$.  The following follows from a general conjecture of Baldi--Urbanik of Zilber--Pink type for variations of mixed Hodge structures. 
\begin{conjecture}\label{conj: zilber pink}
    Suppose the generic fiber of $C$ is Hodge generic and its modified diagonal (or Ceresa) cycle has infinite order complex Abel--Jacobi image. Then for all but finitely many $t \in T(\mathbb{C})$, the class $\Delta_{C_t} \in \CH_1(C_t^3) \otimes \Q$ is non-zero. Moreover, for all but finitely many Hodge generic $t \in T(\mathbb{C})$, the class $[\Delta_{C_t}] \in \Gr_1(C_t^3) \otimes\Q$ is non-zero.
\end{conjecture}

    The first part of the conjecture is a very special case of \cite[Conjecture 4.10]{BaldiUrbanik}, applied to the mixed variation of Hodge structure associated to the normal function of the relative  modified diagonal cycle of $C$. The ``moreover'' part of the conjecture follows from the first part and Corollary \ref{cor: hodge generic}.   

\begin{remark}
    In fact, the authors are not aware of a {\it single} example of a Hodge generic and non-hyperelliptic curve $C$ with $[\Delta_C]$ torsion in $\Gr_1(C^3)$. Ellenberg asked about the existence of such a curve over ten years ago \href{https://mathoverflow.net/questions/179003/non-hyperelliptic-families-of-curves-with-trivial-ceresa-class-or-gross-schoen}{here}. 

\end{remark}

The condition in Conjecture \ref{conj: zilber pink} that the generic fiber $C_t$ is Hodge generic is necessary, as Laga and the first author show in \cite{LagaShnidmanBiellipticPicard} and \cite{LagaShnidmanVanishingCriteria}.  There we find examples of one parameter families of curves $C \to T$ with infinitely many $t \in T(\bar\Q)$ such that $\Delta_{C_t} \in \CH_1(C_t)$ is torsion, but with only finitely many such $t$ of any fixed bounded degree over $\Q$. However, these examples all have  the property that the generic fiber of $C$ is not Hodge generic. In fact, they even have the property that $[\Delta_{C_t}] \in \Gr_1(C_t^3)$ is torsion for all $t$.  

The family $C_t$ considered in Section \ref{sec: S4 curves} is not Hodge generic, so even though we suspect that all but finitely many (possibly all) specializations have $\Delta_{C_t} \neq 0$ (and even $[\Delta_{C_t}] \neq 0$ in the Griffiths group), it is not clear  {\it a priori} that this should be the case, even conjecturally.

\bibliographystyle{abbrv}
\bibliography{pnas-sample}

\end{document}